\documentclass[12pt]{amsart}

\usepackage[T1]{fontenc}
\usepackage[utf8]{inputenc}
\usepackage{amsmath,amssymb}
\usepackage{enumerate}
\usepackage[a4paper,margin=2.5cm]{geometry}
\usepackage[hidelinks]{hyperref}

\theoremstyle{plain}
\newtheorem{theorem}{Theorem}[section]
\newtheorem{lemma}[theorem]{Lemma}
\newtheorem{proposition}[theorem]{Proposition}
\newtheorem{corollary}[theorem]{Corollary}
\theoremstyle{definition}
\newtheorem{definition}[theorem]{Definition}
\newtheorem{example}[theorem]{Example}

\theoremstyle{remark}
\newtheorem{remark}[theorem]{Remark}
\numberwithin{equation}{section}
\numberwithin{figure}{section}

\newcommand{\R}{\mathbb{R}}

\newcommand{\Xb}{{\boldsymbol{\mathfrak{X}}}}

\begin{document}
\title[A Unified Approach to Lancret-Type Characterizations of Curves]
{A Unified Approach to Lancret-Type Characterizations
of Curves in Minkowski $3$-Space}
\author[H. Guerrero Mora]{H\'ector Guerrero Mora}
\address[H. Guerrero Mora]{Departamento de Matem\'aticas,
Universidad del Cauca, Popay\'an, Colombia}
\email{heguerrero@unicauca.edu.co}
\author[W. Sierra]{Willy Sierra}
\address[W. Sierra]{Departamento de Matem\'aticas,
Universidad del Cauca, Popay\'an, Colombia}
\email{wsierra@unicauca.edu.co}
\author[L. E. Portilla]{Luis E. Portilla}
\address[L. E. Portilla]{Departamento de Matem\'aticas,
Universidad del Cauca, Popay\'an, Colombia}
\email{luisportilla@unicauca.edu.co}
\thanks{Corresponding author: Willy Sierra.}

\begin{abstract}
We introduce and study $F$-constant Killing helices in
Minkowski three-space, defined by an orthogonality condition
between a constant-coefficient linear combination of the
Frenet vectors and the restriction of an ambient Killing
field whose squared norm is nonzero and constant along
the curve. For non-null Frenet curves, we establish necessary
and sufficient differential conditions, analyze Killing axes
with constant and nonconstant associated parameters, and
derive a differential equation for a modified Lancret-type
ratio. For pseudo-null and null curves, we obtain
torsion-based characterizations, construct explicit Killing
axes, and establish rigidity results that force these axes
to be parallel under suitable conditions. A null-curve example distinguishes our family from
previously studied whirl and generalized slant helices.
These results provide a unified treatment of Lancret-type
characterizations across the three Frenet classes of
Minkowski space.
\end{abstract}



\dedicatory{
The first author dedicates this work
to the Creator of all things.}

\maketitle
\section{Introduction}\label{sec:introduction}

A classical problem in the differential geometry of
curves is to characterize geometrically distinguished
families through relations among their Frenet
invariants. One of the fundamental examples is
Lancret's theorem, which states that a nonplanar
Frenet curve in Euclidean three-space is a general
helix if and only if its torsion is proportional
to its curvature. Geometrically, this means that
the tangent vector makes a constant angle with
a fixed direction; see \cite{LancretTheorem}.
This result has motivated numerous extensions
in which the tangent direction is replaced by
other elements of the Frenet frame or more general
geometrically defined vector fields.

Among these extensions, Izumiya and Takeuchi
introduced slant helices and obtained a
characterization in terms of Frenet invariants
\cite{IzumiyaSlantHelix}, while Chen studied
the intrinsic characterization of rectifying
curves \cite{ChenRectifyingCurvesSpaces}.
Other generalizations have led to the study
of whirl curves and related families
\cite{Hector Wirl curve in space,
Lucas Generalization of whirl curve in space}.

In Minkowski three-space, the indefinite metric
introduces additional difficulties. Curves must
be distinguished according to their causal
character, and the Frenet equations take
different forms for non-null Frenet, pseudo-null,
and null curves. General helices and related
families have been investigated in
semi-Riemannian space forms
\cite{GeneralHelix spaceForm,
FerrandezForNonnullCurves}, while slant helices
and rectifying curves have been studied
in the Lorentzian setting
\cite{PositionVector Slant helice in Minkowski,
Ali Slant Helice in Minkowski,
RectifyingCurves in Minkowski2003,
PascualOrtegaSlantHelices}.
In particular, Lucas and Ortega-Yag\"ues
\cite{PascualOrtegaSlantHelices} developed a
generalized notion of slant helix using
Killing vector fields along curves, obtaining
characterizations for different causal classes.

A related approach was developed by Lucas and
Ortega-Yag\"ues
\cite{Lucas Generalization of whirl curve in space},
who introduced a generalization of helices
in Euclidean three-space based on vector fields
whose components in the Frenet frame are constant.
These fields, called $F$-constant vector fields,
are compared with a fixed ambient direction.
In particular, their orthogonality to the
fixed direction leads to Lancret-type
characterizations.
A subsequent study by the same authors
\cite{LucasOrtegaNaturalEquations2026} develops natural
equations for several Euclidean helices associated with
$F$-constant fields, including combinations of all three
Frenet vectors. In these Euclidean studies, the axis remains
a fixed ambient direction.

Guerrero Mora and Sierra \cite{Hec-Will2025} studied
general whirl curves in Minkowski three-space,
imposing proportionality between the tangent
and normal components of a Killing axis. They
obtained Lancret-type characterizations for
non-null Frenet, pseudo-null, and null curves.
In another setting, Portilla and Guerrero Mora
\cite{PortillaGuerreroContactWhirl} introduced
contact whirl curves in Lorentzian Sasakian
three-manifolds, using the Frenet components
relative to the Reeb vector field. These works
motivate more general orthogonality conditions
involving Killing axes.

The purpose of the present paper is to study
such a condition in Minkowski three-space.
Let $\gamma$ be a regular curve admitting
an appropriate Frenet frame $\{T,N,B\}$.
We consider the existence of a Killing
vector field $V$ along $\gamma$ satisfying
\begin{equation}\label{eq:intro-orthogonality}
\langle aT+bN+cB,V\rangle=0,
\end{equation}
where $a,b,c$ are real constants, not all zero.
We require $V$ to be the restriction of an
ambient Killing vector field and focus on
Killing axes whose squared norm is nonzero
and constant along the curve.

The distinction from the preceding approaches
is twofold. First, when $c=0$ and $a,b\neq0$,
condition \eqref{eq:intro-orthogonality}
takes the tangent--normal proportionality
form considered in \cite{Hec-Will2025}.
Allowing $c\neq0$ introduces the binormal
component and leads to additional differential
constraints involving the three Frenet
directions. Second, unlike the fixed directions
used in the Euclidean setting of
\cite{Lucas Generalization of whirl curve in space},
our Killing axes need not be parallel.
The squared norm is required to be constant
only along $\gamma$, rather than throughout
the ambient space. This distinction is
essential, since an ambient Killing field
of globally constant squared norm in
Minkowski three-space is necessarily parallel.

We call curves satisfying this geometric
condition $F$-constant Killing helices.
Our objective is to determine necessary and
sufficient conditions for their existence,
taking into account the geometry of each
causal class. To this end, we first establish
differential characterizations of restrictions
of ambient Killing fields directly from their
affine representation in Minkowski space.
This provides an independent foundation
for the subsequent analysis. The main results
are formulated under the coefficient and
nondegeneracy assumptions specified in each statement.

For non-null Frenet curves, we derive a
differential characterization in terms
of the curvature, torsion, and components
of the Killing axis. We distinguish
parallel axes, axes with a nonzero constant
associated parameter, and those for which
this parameter is nonconstant.
We also obtain a factorized differential
equation for a modified Lancret-type ratio
when the corresponding $F$-constant field
is non-null.

For pseudo-null curves, we obtain
differential conditions on the pseudo-torsion
and explicit expressions for Killing axes.
In particular, we establish rigidity
results that force the axes to be parallel
when the binormal component of the axis
does not vanish, under the stated
nondegeneracy assumptions.
For null curves, we derive torsion-based
characterizations in the nonconstant-torsion setting,
study a particular family of axes in the constant-torsion
case, and identify conditions under which
the associated Killing axes must be parallel.
We also examine the special case in which
the binormal coefficient vanishes.

These results extend the tangent--normal
orthogonality framework of
\cite{Hec-Will2025} by incorporating the
binormal direction, while revealing
different behaviors of Killing axes
across the three causal classes.
In particular, the rigidity phenomena
in the degenerate Frenet cases contrast
with the broader differential behavior
available for non-null Frenet curves.

The paper is organized as follows.
Section~2 recalls the Frenet equations
in Minkowski three-space and establishes
the differential criteria for restrictions
of ambient Killing vector fields.
Section~3 develops the characterizations
of $F$-constant Killing helices, treating
non-null Frenet, pseudo-null, and null
curves separately.

\section{Preliminaries}
We recall the Frenet equations for the three Frenet classes of curves
considered in this paper and the basic properties of ambient Killing
vector fields in Minkowski three-space. We then establish differential
criteria for a vector field along a curve to be the restriction of an
ambient Killing field.

\subsection{Frenet frames in Minkowski three-space}
Throughout the paper, $\R_1^3$ denotes Minkowski three-space, namely,
$\R^3$ endowed with the Lorentzian metric
\[
\langle\cdot,\cdot\rangle=-dx^2+dy^2+dz^2,
\]
where $(x,y,z)$ are the standard Cartesian coordinates. A nonzero
vector $v\in\R_1^3$ is spacelike, timelike, or null according as
$\langle v,v\rangle$ is positive, negative, or zero, respectively.

All curves and vector fields are assumed to be smooth. Let
$\alpha:I\to\R_1^3$ be a regular curve on an open interval $I$, and
write $T=\alpha'$. Here and below, a prime denotes differentiation
with respect to the curve parameter, using the canonical identification
of tangent spaces of $\R_1^3$ by translations. The curve is called
spacelike, timelike, or null according to the causal character of $T$.
We use an arc-length parameter for non-null curves, so that
\[
\langle T,T\rangle=\pm1.
\]
For null curves, we consider curves with nonzero acceleration and use
a pseudo-arc-length parameter, normalized by
\[
\langle\alpha'',\alpha''\rangle=1.
\]

Following \cite{ThesisWalrave}, we use the following Frenet equations,
whose form depends on the causal character of the curve and its
acceleration.

\smallskip
\noindent\emph{Non-null Frenet curves.}
For a non-null curve with non-null acceleration, the Frenet frame
$\{T,N,B\}$ satisfies
\begin{equation}\label{ecuaciones de Frenet}
\begin{aligned}
T'&=\varepsilon_2\kappa N,\\
N'&=-\varepsilon_1\kappa T+\varepsilon_3\tau B,\\
B'&=-\varepsilon_2\tau N.
\end{aligned}
\end{equation}
Here $\kappa\neq0$ and $\tau$ denote the curvature and torsion,
respectively. The frame is pseudo-orthonormal, with
\[
\langle T,T\rangle=\varepsilon_1,\qquad
\langle N,N\rangle=\varepsilon_2,\qquad
\langle B,B\rangle=\varepsilon_3,
\]
where $\varepsilon_i\in\{-1,1\}$ and
$\varepsilon_1\varepsilon_2\varepsilon_3=-1$.
All mixed inner products vanish. The data
$\{\kappa,\tau,T,N,B\}$ form the Frenet--Serret apparatus
of $\alpha$.

\smallskip
\noindent\emph{Pseudo-null curves.}
For a spacelike curve with nonzero null acceleration, the Frenet frame
satisfies
\begin{equation}\label{ecuaciones de Frenet. pseudo-null curve.}
\begin{aligned}
T'&=N,\\
N'&=\tau N,\\
B'&=T-\tau B.
\end{aligned}
\end{equation}
Its nonzero frame inner products are
\[
\langle T,T\rangle=1,\qquad \langle N,B\rangle=-1;
\]
all other pairings of frame vectors vanish. The function $\tau$ is
called the pseudo-torsion.

\smallskip
\noindent\emph{Null curves.}
For a null curve parameterized by pseudo-arc length, the Frenet
equations are
\begin{equation}\label{ecuaciones de Frenet. null curve.}
\begin{aligned}
T'&=N,\\
N'&=\tau T+B,\\
B'&=\tau N.
\end{aligned}
\end{equation}
The nonzero frame inner products are
\[
\langle N,N\rangle=1,\qquad \langle T,B\rangle=-1;
\]
all other pairings vanish. Here $\tau$ denotes the torsion of the
null curve.

We use the Lorentzian cross product defined by
\begin{equation}\label{eq:lorentzian-cross-product}
\langle X\times Y,Z\rangle=\det(X,Y,Z),
\end{equation}
where the determinant is computed with respect to the standard
orientation of $\R_1^3$. Whenever $X$ and $Y$ are linearly
independent, $X\times Y\neq0$ and
\[
\operatorname{span}\{X,Y\}^{\perp}
=\operatorname{span}\{X\times Y\}.
\]

\subsection{Killing vector fields}
Let $(M,\langle\cdot,\cdot\rangle)$ be a semi-Riemannian manifold
with Levi-Civita connection $\nabla$. We denote the spaces of smooth
vector fields on $M$ and along a curve $\alpha:I\to M$ by
$\Xb(M)$ and $\Xb(\alpha)$, respectively. A vector field
$V\in\Xb(M)$ is Killing if
\[
\langle\nabla_XV,Y\rangle+
\langle\nabla_YV,X\rangle=0,
\qquad X,Y\in\Xb(M).
\]
For a Killing field, one has
\[
\operatorname{grad}\langle V,V\rangle=-2\nabla_VV.
\]
Thus, on a connected semi-Riemannian manifold, a Killing field has
constant squared norm if and only if $\nabla_VV=0$; see
\cite{TextOneill}.

Every ambient Killing field on $\R_1^3$ has the affine form
\begin{equation}\label{eq:ambient-killing-field}
V(p)=q+Ap,
\end{equation}
where $q\in\R_1^3$ is constant and
$A\in\mathfrak{so}(1,2)$ is a constant endomorphism satisfying
\[
\langle AX,Y\rangle+\langle X,AY\rangle=0,
\qquad X,Y\in\R_1^3.
\]
In dimension three, an ambient Killing field with globally constant
squared norm must be parallel. Indeed, global constancy yields
\[
0=\nabla_VV=Aq+A^2p
\]
for every $p\in\R_1^3$, and therefore $A^2=0$. Consequently,
\[
\langle AX,AY\rangle=-\langle X,A^2Y\rangle=0,
\qquad X,Y\in\R_1^3.
\]
Thus $\operatorname{Im}A$ is totally isotropic. Since the metric is
nondegenerate and the ambient dimension is three,
$\operatorname{rank}A\leq1$. On the other hand,
$\langle A\,\cdot,\cdot\rangle$ is an alternating bilinear form,
so $\operatorname{rank}A$ is even. Hence $A=0$, and $V$ is a
translation field.

In this paper, we impose constancy of the squared norm only along
the curve, not on the entire ambient space. This distinction allows
Killing axes that are not parallel.

\subsection{Killing fields along curves}
Killing fields along curves have also been studied through variational
conditions, starting with the work of Langer and Singer
\cite{LangerVariation,LangerSinger2}; see also
\cite{GeneralHelix spaceForm,FerrandezForNonnullCurves}.
Here we adopt an ambient definition: a vector field
$V\in\Xb(\alpha)$ along a regular curve
$\alpha:I\to\R_1^3$ is called a \emph{Killing vector field
along $\alpha$} if it is the restriction of an ambient Killing
vector field on $\R_1^3$.

Let $T=\alpha'$. The ambient Killing equation implies
$\langle V',T\rangle=0$. If in addition
$\langle V,V\rangle$ is constant along $\alpha$, then
$\langle V',V\rangle=0$. Hence, on any open subinterval
$J\subseteq I$ where $T$ and $V$ are pointwise linearly
independent, there is a unique smooth function
$\lambda:J\to\R$ such that
\begin{equation}\label{propiedadKilling}
V'=\lambda T\times V.
\end{equation}
Indeed, the common orthogonal complement of $T$ and $V$ is
$\operatorname{span}\{T\times V\}$. We emphasize that the
independence hypothesis cannot be omitted from this
existence-and-uniqueness statement.

We now give necessary and sufficient conditions for a field along a
curve to be the restriction of an ambient Killing field. The three
causal cases are stated separately so that they can be referenced in
the main results, but their proofs follow from a common reconstruction
argument based on \eqref{eq:ambient-killing-field}. For related
variational characterizations, see
\cite{PascualOrtegaSlantHelices,GimenezForNullCurves}.

\begin{proposition}[Non-null Frenet curves]\label{equivalenciaKilling}
Let $\alpha$ be a non-null Frenet curve in $\R_1^3$.
A vector field $V\in\Xb(\alpha)$ is the restriction of an
ambient Killing field if and only if
\begin{align}
\langle V',T\rangle&=0,
\label{eq:killing-frenet-1}\\
\langle V'',N\rangle&=0,
\label{eq:killing-frenet-2}\\
\left\langle
\left(\frac{V''}{\kappa}\right)'
+\varepsilon_1\varepsilon_2\kappa V',B
\right\rangle&=0.
\label{eq:killing-frenet-3}
\end{align}
\end{proposition}

\begin{proposition}[Pseudo-null curves]
\label{equivalenciaKilling pseudo-null curve}
Let $\alpha$ be a pseudo-null curve in $\R_1^3$.
A vector field $V\in\Xb(\alpha)$ is the restriction of an
ambient Killing field if and only if
\begin{align*}
\langle V',T\rangle&=0,\\
\langle V'',N\rangle&=0,\\
\langle V'''-\tau V'',B\rangle&=0.
\end{align*}
\end{proposition}

\begin{proposition}[Null curves]
\label{equivalenciaKilling null curve}
Let $\alpha$ be a null curve in $\R_1^3$ parameterized by
pseudo-arc length. A vector field $V\in\Xb(\alpha)$ is the
restriction of an ambient Killing field if and only if
\begin{align*}
\langle V',T\rangle&=0,\\
\langle V'',N\rangle&=0,\\
\langle V'''-\tau V',B\rangle&=0.
\end{align*}
\end{proposition}

\begin{proof}[Proof of Propositions~
\ref{equivalenciaKilling},
\ref{equivalenciaKilling pseudo-null curve},
and \ref{equivalenciaKilling null curve}]
The three Frenet systems can be written in the common form
\[
T'=\mu N,\qquad
N'=\beta_TT+\beta_NN+\beta_BB,
\]
where $\mu$ is nowhere zero and the coefficients are
\[
\begin{array}{c|cccc}
&\mu&\beta_T&\beta_N&\beta_B\\ \hline
\text{Non-null Frenet}&\varepsilon_2\kappa
&-\varepsilon_1\kappa&0&\varepsilon_3\tau\\
\text{Pseudo-null}&1&0&\tau&0\\
\text{Null}&1&\tau&0&1
\end{array}
\]
We prove that $V$ is the restriction of an ambient Killing field if
and only if
\begin{align}
\langle V',T\rangle&=0,
\label{eq:killing-common-1}\\
\langle V'',N\rangle&=0,
\label{eq:killing-common-2}\\
\left\langle
\left(\frac{V''}{\mu}\right)'
-\beta_TV'-\frac{\beta_N}{\mu}V'',B
\right\rangle&=0.
\label{eq:killing-common-3}
\end{align}

\smallskip
\noindent\emph{Necessity.}
Suppose $V=X\circ\alpha$ for an ambient Killing field
$X(p)=q+Ap$. Since $A$ is constant,
\[
V'=AT,\qquad V''=\mu AN.
\]
Skew-symmetry gives \eqref{eq:killing-common-1} and
\eqref{eq:killing-common-2}. Moreover,
\[
\left(\frac{V''}{\mu}\right)'
=AN'=\beta_TV'+\frac{\beta_N}{\mu}V''+\beta_BAB.
\]
Taking the inner product with $B$ and using
$\langle AB,B\rangle=0$ yields \eqref{eq:killing-common-3}.

\smallskip
\noindent\emph{Sufficiency.}
Conversely, assume \eqref{eq:killing-common-1}--
\eqref{eq:killing-common-3}. Differentiating
$\langle V',T\rangle=0$ gives
\[
\left\langle\frac{V''}{\mu},T\right\rangle
+\langle V',N\rangle=0.
\]
Together with the first two conditions, this shows that the
assignments
\begin{equation}\label{eq:killing-common-reconstruction}
A_sT=V',\qquad A_sN=\frac{V''}{\mu}
\end{equation}
are compatible with skew-symmetry. Define $A_sB$ by
\[
\begin{aligned}
\langle A_sB,T\rangle&=-\langle V',B\rangle,\\
\langle A_sB,N\rangle&=-\left\langle\frac{V''}{\mu},B\right\rangle,\\
\langle A_sB,B\rangle&=0.
\end{aligned}
\]
Since $\{T,N,B\}$ is a basis and the metric is nondegenerate,
these equations determine a unique $A_sB$. Thus, for each $s$,
there is a unique skew-symmetric endomorphism
$A_s:\R_1^3\to\R_1^3$ satisfying
\eqref{eq:killing-common-reconstruction}. The family $A_s$ is
smooth.

Differentiating $A_sT=V'$ and using $T'=\mu N$ gives
\[
A_s'T=V''-\mu A_sN=0.
\]
Similarly,
\[
A_s'N=
\left(\frac{V''}{\mu}\right)'
-\beta_TV'-\frac{\beta_N}{\mu}V''-\beta_BA_sB.
\]
Condition \eqref{eq:killing-common-3} and skew-symmetry of
$A_s$ imply $\langle A_s'N,B\rangle=0$. Since the derivative
$A_s'$ is also skew-symmetric and $A_s'T=0$, we have
\[
\langle A_s'N,T\rangle=0,
\qquad\langle A_s'N,N\rangle=0.
\]
Nondegeneracy of the metric now gives $A_s'N=0$.
Finally, skew-symmetry of $A_s'$ yields
\[
\langle A_s'B,T\rangle=
\langle A_s'B,N\rangle=
\langle A_s'B,B\rangle=0,
\]
and hence $A_s'B=0$. Therefore $A_s'=0$, so $A_s=A$ is a
constant skew-symmetric endomorphism. Since
\[
V'=AT=(A\alpha)',
\]
there is a constant vector $q\in\R_1^3$ such that
$V=q+A\alpha$. Thus $V$ is the restriction of an ambient
Killing field, as required.

Substituting the coefficients in the table into
\eqref{eq:killing-common-3} gives the third condition in each
proposition; in the non-null Frenet case, the equation is
multiplied by $\varepsilon_2$. This completes the proof.
\end{proof}

\section{Main results}\label{sec:main-results}

We begin by introducing the geometric condition
underlying the characterizations developed in this
section.

\begin{definition}\label{def:killing-axis}
Let $\gamma:I\to\R_1^3$ be a regular curve admitting
a Frenet frame $\{T,N,B\}$, and let $a,b,c\in\R$
be constants, not all zero. Consider the
$F$-constant vector field
\[
W=aT+bN+cB
\]
along $\gamma$. The curve $\gamma$ is called an
\emph{$F$-constant Killing helix of type $(a,b,c)$}
if there exists a Killing vector field $V$ along
$\gamma$, with nonzero constant squared norm
\[
\langle V,V\rangle=\varepsilon\neq0,
\]
such that $\langle W,V\rangle=0$ throughout $I$.  Any such vector field $V$ is called a \emph{Killing axis} of $\gamma$.
\end{definition}

Recall that, by our definition, a Killing vector
field along $\gamma$ is the restriction of an
ambient Killing field on $\R_1^3$. A Killing axis
is called \emph{parallel} if $V'=0$, or equivalently,
if it is the restriction of a constant ambient
vector field.

We investigate $F$-constant Killing helices
separately for non-null Frenet curves, pseudo-null
curves, and null curves.

\subsection{Non-null Frenet curves}
We first consider $F$-constant Killing helices among non-null
Frenet curves. Throughout this subsection, $a,b\neq0$ and
$c\in\R$, and the type $(a,b,c)$ is understood in the sense
of Definition~\ref{def:killing-axis}. We choose the binormal
$B$ so that the Frenet frame is positively oriented,
$\det(T,N,B)=1$. In particular,
\[
T\times N=\varepsilon_3B,
\qquad T\times B=-\varepsilon_2N.
\]
We first derive a reduced system for Killing axes and then
obtain differential characterizations, including the cases
of constant and nonconstant associated Killing parameters.

Let $V=xT+yN+zB$ be a vector field along a non-null
Frenet curve. For later use, set
\begin{equation}\label{eq:frenet-Q}
Q=\varepsilon_1\frac{a}{b}x
+\varepsilon_3\frac{c}{b}z.
\end{equation}

\begin{lemma}\label{lem:reduced-killing-system}
Let $\gamma$ be a non-null Frenet $F$-constant Killing
helix of type $(a,b,c)$ in $\R_1^3$. Suppose that it
admits a Killing axis $V$ with
$\langle V,V\rangle=\varepsilon\neq0$. Writing
$V=xT+yN+zB$, the component functions satisfy
\begin{equation}\label{eq:reduced-system}
\begin{aligned}
x'&=-\varepsilon_1\varepsilon_2\kappa Q,\\
z'&=\varepsilon_2\varepsilon_3Q(\tau-\lambda),\\
z\lambda'&=\varepsilon_2\varepsilon_3Q\lambda^2,
\end{aligned}
\end{equation}
where $Q$ is defined in \eqref{eq:frenet-Q} and
$\lambda$ is the unique smooth function such that
$V'=\lambda T\times V$.
\end{lemma}

\begin{proof}
The orthogonality condition
$\langle aT+bN+cB,V\rangle=0$ gives
$y=-\varepsilon_2Q$. Consequently,
\[
V=xT-\varepsilon_2QN+zB,
\]
and the constant-squared-norm condition becomes
\begin{equation}\label{eq:reduced-norm}
\varepsilon_1x^2+\varepsilon_2Q^2
+\varepsilon_3z^2=\varepsilon.
\end{equation}
Differentiating the expression for $V$ and using
\eqref{ecuaciones de Frenet}, we obtain
\[
V'= 
\left(x'+\varepsilon_1\varepsilon_2\kappa Q\right)T
+\varepsilon_2\left(\kappa x-Q'-\tau z\right)N +\left(z'-\varepsilon_2\varepsilon_3\tau Q\right)B.
\]
Since $V$ is the restriction of an ambient Killing field
and its squared norm is constant along $\gamma$,
\[
\langle V',T\rangle=\langle V',V\rangle=0.
\]
Moreover, $T$ and $V$ are pointwise linearly independent.
Indeed, if $V=fT$ at some point, the axis condition and
$a\neq0$ give $f=0$, contradicting
$\langle V,V\rangle=\varepsilon\neq0$.
Thus \eqref{propiedadKilling} applies. By the chosen
orientation of the Frenet frame,
\begin{equation}\label{eq:reduced-killing-derivative}
V'=\lambda T\times V
=-\varepsilon_2\lambda zN
-\varepsilon_2\varepsilon_3\lambda QB.
\end{equation}
Comparing the $T$- and $B$-components gives
\[
x'=-\varepsilon_1\varepsilon_2\kappa Q,
\qquad
z'=\varepsilon_2\varepsilon_3Q(\tau-\lambda),
\]
while the $N$-component yields the auxiliary identity
\begin{equation}\label{eq:reduced-auxiliary}
\kappa x-Q'=(\tau-\lambda)z.
\end{equation}

To obtain the remaining equation, differentiate
\eqref{eq:reduced-killing-derivative}. The coefficient
of $N$ in $V''$ is
\[
-\varepsilon_2(\lambda z)'
+\varepsilon_3\lambda\tau Q.
\]
Since $\langle V'',N\rangle=0$ by
Proposition~\ref{equivalenciaKilling}, we have
\[
(\lambda z)'=\varepsilon_2\varepsilon_3
\lambda\tau Q.
\]
Using the expression for $z'$ above, we conclude that
\[
z\lambda'=\varepsilon_2\varepsilon_3\lambda\tau Q
-\lambda z'
=\varepsilon_2\varepsilon_3Q\lambda^2.
\]
This completes the proof.
\end{proof}

\begin{proposition}[Differential characterization of
$F$-constant Killing helices]
\label{prop:frenet-killing-characterization}
Let $\gamma$ be a non-null Frenet curve in $\R_1^3$,
with Frenet--Serret apparatus $\{\kappa,\tau,T,N,B\}$,
and fix $\varepsilon\neq0$. Then $\gamma$ is an
$F$-constant Killing helix of type $(a,b,c)$ admitting
a Killing axis of squared norm $\varepsilon$ if and
only if there exist smooth functions $x,z,\lambda$
satisfying \eqref{eq:reduced-system},
\eqref{eq:reduced-auxiliary}, \eqref{eq:reduced-norm},
and
\begin{equation}\label{eq:frenet-third-killing-condition}
\left(\frac{z\lambda^2+Q\lambda'}{\kappa}\right)'
+x\lambda'=0,
\end{equation}
where $Q$ is given by \eqref{eq:frenet-Q}.
In that case, a Killing axis is
\[
V=xT-\varepsilon_2QN+zB.
\]
\end{proposition}

\begin{proof}
\emph{Necessity.}
Let $V$ be a Killing axis with
$\langle V,V\rangle=\varepsilon\neq0$.
By Lemma~\ref{lem:reduced-killing-system}, its
components satisfy \eqref{eq:reduced-system},
\eqref{eq:reduced-auxiliary}, and \eqref{eq:reduced-norm}.
It remains to verify \eqref{eq:frenet-third-killing-condition}.

Differentiating \eqref{eq:reduced-killing-derivative}
and using the Frenet equations and
$\langle V'',N\rangle=0$, we obtain
\begin{equation}\label{eq. aux for 3.3}
V''=\varepsilon_1\varepsilon_2\kappa z\lambda T
-\varepsilon_2\varepsilon_3
\bigl[z\tau\lambda+(Q\lambda)'\bigr]B.
\end{equation}
Consequently,
\[
\begin{aligned}
\langle V'',B\rangle
&=-\varepsilon_2\bigl[z\tau\lambda+(Q\lambda)'\bigr]
=-\varepsilon_2\bigl[\kappa x\lambda
+z\lambda^2+Q\lambda'\bigr],
\end{aligned}
\]
where the second equality follows from
\eqref{eq:reduced-auxiliary}. Also,
\[
\langle V',B\rangle=-\varepsilon_2\lambda Q.
\]
Since $B'=-\varepsilon_2\tau N$ and
$\langle V'',N\rangle=0$, the third condition in
Proposition~\ref{equivalenciaKilling} becomes
\[
0=\left(\frac{\langle V'',B\rangle}{\kappa}\right)'
+\varepsilon_1\varepsilon_2\kappa
\langle V',B\rangle.
\]
Substitution, followed by the identity
$x'=-\varepsilon_1\varepsilon_2\kappa Q$, gives
\[
0=-\varepsilon_2 \left(x\lambda+ \frac{z\lambda^2+Q\lambda'}{\kappa}\right)' -\varepsilon_1\kappa Q\lambda =-\varepsilon_2\left[ \left(\frac{z\lambda^2+Q\lambda'}{\kappa}\right)' +x\lambda'\right].
\]
Hence \eqref{eq:frenet-third-killing-condition} holds.

\smallskip
\noindent\emph{Sufficiency.}
Conversely, suppose that $x,z,\lambda$ satisfy the
stated conditions, and define
\[
V=xT-\varepsilon_2QN+zB.
\]
The definition of $Q$ ensures
$\langle aT+bN+cB,V\rangle=0$,
while \eqref{eq:reduced-norm} gives
$\langle V,V\rangle=\varepsilon\neq0$.
We verify the three conditions in
Proposition~\ref{equivalenciaKilling}.

Differentiating $V$ and using the reduced system and
\eqref{eq:reduced-auxiliary} yields
\eqref{eq:reduced-killing-derivative}; hence
$\langle V',T\rangle=0$. A second differentiation gives
\[
\langle V'',N\rangle
=-(\lambda z)'
+\varepsilon_2\varepsilon_3\lambda\tau Q=0,
\]
where the last equality follows from the second and
third equations of \eqref{eq:reduced-system}.

Set
\[
H=z\tau\lambda+(Q\lambda)'
=\kappa x\lambda+z\lambda^2+Q\lambda',
\]
using \eqref{eq:reduced-auxiliary}. We may now use
\eqref{eq. aux for 3.3}, since the second Killing
condition has been verified. Differentiating gives
\[
\begin{aligned}
V'''={}&\varepsilon_1\varepsilon_2(\kappa z\lambda)'T
+\left(\varepsilon_1\kappa^2z\lambda
+\varepsilon_3\tau H\right)N
-\varepsilon_2\varepsilon_3H'B.
\end{aligned}
\]
Therefore,
\[
\begin{aligned}
 \left\langle
\left(\frac{V''}{\kappa}\right)'
+\varepsilon_1\varepsilon_2\kappa V',B
\right\rangle &=-\varepsilon_2\left(\frac{H}{\kappa}\right)'
-\varepsilon_1\kappa\lambda Q
=-\varepsilon_2\left[
\left(\frac{z\lambda^2+Q\lambda'}{\kappa}\right)'
+x\lambda'\right]\\
& =0.
\end{aligned}
\]
The last equality is exactly
\eqref{eq:frenet-third-killing-condition}.
Thus all three conditions of
Proposition~\ref{equivalenciaKilling} hold, so $V$
is the restriction of an ambient Killing field.
Together with the orthogonality and squared-norm
conditions, this proves the assertion.
\end{proof}

\begin{proposition}[$F$-constant Killing helices
with parallel Killing axes]
\label{prop:frenet-parallel-axis}
Let $\gamma$, $a,b,c$, and $\varepsilon\neq0$ be as
in Proposition~\ref{prop:frenet-killing-characterization}.
Set
\[
W=aT+bN+cB,\qquad
D=\langle W,W\rangle
=\varepsilon_1a^2+\varepsilon_2b^2+\varepsilon_3c^2,
\]
and
$H=\varepsilon_1b^2\kappa^2
+\varepsilon_2(a\kappa-c\tau)^2
+\varepsilon_3b^2\tau^2.$
Then $\gamma$ admits a parallel Killing axis of squared
norm $\varepsilon$ if and only if one of the following
conditions holds:
\begin{enumerate}[(i)]
\item $D=0$, $\varepsilon>0$, and
\[
\frac{\tau}{\kappa}=\varepsilon_2\frac{c}{a}.
\]
\item $D\neq0$, $H$ is nowhere zero,
$-DH$ has the same sign as $\varepsilon$, and
\[
\det(W,W',W'')=0.
\]
\end{enumerate}
In either case, the axis is the restriction of a
constant vector $V_0\in\R_1^3$.
\end{proposition}

\begin{proof}
Suppose that $\gamma$ admits a parallel Killing axis
$V_0$ with $\langle V_0,V_0\rangle=\varepsilon\neq0$.
Then
\[
\langle W,V_0\rangle
=\langle W',V_0\rangle
=\langle W'',V_0\rangle=0.
\]
The Frenet equations give
\[
W'=-\varepsilon_1b\kappa T
+\varepsilon_2(a\kappa-c\tau)N
+\varepsilon_3b\tau B,
\]
so that $\langle W,W\rangle=D$,
$\langle W',W'\rangle=H$, and
$\langle W,W'\rangle=0$.

\smallskip
\noindent\emph{Case $D=0$.}
Since $a\neq0$, $W$ is a nonzero null field. The
orthogonal plane $V_0^\perp$ is nondegenerate and
contains $W$; it is therefore Lorentzian. Both $W$
and $W'$ lie in this plane, with
$\langle W,W'\rangle=0$. The orthogonal complement
of the null line spanned by $W$ within $V_0^\perp$
is that same line. Thus $W'=fW$ for some function $f$.
Comparing the $T$- and $B$-components gives
\[
fa=-\varepsilon_1b\kappa,
\qquad fc=\varepsilon_3b\tau,
\]
and hence
\[
\tau=\varepsilon_2\frac{c}{a}\kappa.
\]
Also, a non-null vector orthogonal to a nonzero
null vector in $\R_1^3$ must be spacelike;
therefore $\varepsilon>0$.

Conversely, assume $D=0$, $\varepsilon>0$, and
$\tau=\varepsilon_2(c/a)\kappa$. The Frenet equations
and $D=0$ imply
\[
W'=-\varepsilon_1\frac{b\kappa}{a}W.
\]
Thus $W(s)$ spans a fixed null line in $\R_1^3$.
Choose a constant spacelike vector $V_0$ orthogonal
to that line with $\langle V_0,V_0\rangle=\varepsilon$.
Then $\langle W,V_0\rangle=0$, so $V_0$ is a
parallel Killing axis.

\smallskip
\noindent\emph{Case $D\neq0$.}
Since $b\kappa\neq0$, the expression for $W'$ shows
that $W'\neq0$. As $W$ is non-null and
$\langle W,W'\rangle=0$, the fields $W,W'$ are
linearly independent. Both lie in $V_0^\perp$,
and hence span that plane. Since $W''$ also lies
in $V_0^\perp$,
\[
\det(W,W',W'')=0.
\]
With $C=W\times W'$, the Lorentzian cross-product
identity gives
\[
\langle C,C\rangle
=-\bigl(\langle W,W\rangle\langle W',W'\rangle
-\langle W,W'\rangle^2\bigr)=-DH.
\]
Because $C$ is proportional to the non-null vector
$V_0$, it follows that $H\neq0$ and $-DH$ has
the same sign as $\varepsilon$.

Conversely, suppose the conditions in (ii) hold.
Since $W,W'$ are linearly independent, the vanishing
determinant implies
\[
W''=\alpha W+\beta W'
\]
for smooth functions $\alpha,\beta$. Consequently,
\[
C'=W\times W''=\beta C.
\]
As $\langle C,C\rangle=-DH\neq0$, the normalized
vector $C/\sqrt{|\langle C,C\rangle|}$ is constant.
Therefore,
\[
V_0=\sqrt{|\varepsilon|}
\frac{C}{\sqrt{|\langle C,C\rangle|}}
\]
is constant and satisfies
$\langle V_0,V_0\rangle=\varepsilon$ and
$\langle W,V_0\rangle=0$. It is thus a parallel
Killing axis, completing the proof.
\end{proof}

\begin{corollary}[Nonzero constant Killing parameter]
\label{cor:frenet-constant-lambda}
Under the hypotheses of
Proposition~\ref{prop:frenet-killing-characterization},
$\gamma$ admits a Killing axis of squared norm
$\varepsilon\neq0$ whose associated parameter is a
nonzero constant $\lambda_0$ if and only if
$\kappa$ and $\tau$ are constant,
\[
\lambda_0=\tau-\varepsilon_2\frac{c}{a}\kappa\neq0,
\]
and $\rho=\varepsilon_1\frac{c^2}{a^2}+\varepsilon_3$ has the same sign as $\varepsilon$. In that case, $Q=0$ and
\[
x=\varepsilon_2\frac{c}{a}z,
\qquad z^2\rho=\varepsilon,
\]
where $z\neq0$ is constant. A Killing axis is  
$V=z\left(\varepsilon_2\frac{c}{a}T+B\right).$
\end{corollary}

\begin{proof}
Suppose that $V$ is a Killing axis with
$\lambda\equiv\lambda_0\neq0$. The last equation of
\eqref{eq:reduced-system} gives $Q=0$; hence its
first two equations yield $x'=z'=0$. From
\eqref{eq:frenet-Q},
\[
x=\varepsilon_2\frac{c}{a}z.
\]
Since $\langle V,V\rangle=\varepsilon\neq0$, we have
$z\neq0$, and \eqref{eq:reduced-norm} becomes
\[
\varepsilon=z^2\left(
\varepsilon_1\frac{c^2}{a^2}+\varepsilon_3\right)
=z^2\rho.
\]
Thus $\rho$ and $\varepsilon$ have the same sign. Moreover, \eqref{eq:reduced-auxiliary} gives  $ \tau=\lambda_0+\varepsilon_2\frac{c}{a}\kappa.$
The final condition of Proposition~\ref{prop:frenet-killing-characterization}
reduces to
\[
\left(\frac{z\lambda_0^2}{\kappa}\right)'=0.
\]
Because $z\lambda_0\neq0$, it follows that
$\kappa'=0$, and hence $\tau'=0$.

Conversely, assume the stated conditions. Choose a
nonzero constant $z$ such that $z^2\rho=\varepsilon$,
and set
\[
x=\varepsilon_2\frac{c}{a}z,
\qquad\lambda=\lambda_0.
\]
Then $Q=0$, and the constant functions $x,z,\lambda$
satisfy \eqref{eq:reduced-system},
\eqref{eq:reduced-auxiliary}, and
\eqref{eq:reduced-norm}. Since $\kappa$ is constant,
\eqref{eq:frenet-third-killing-condition} also holds.
Proposition~\ref{prop:frenet-killing-characterization}
then gives the stated Killing axis.
\end{proof}

\begin{theorem}\label{thm.  for frenet curves}
Let $\gamma$, $a,b,c$ be as in
Proposition~\ref{prop:frenet-killing-characterization},
and let $J$ be a connected open subinterval of the
parameter domain. Fix $\varepsilon\neq0$. Then
$\gamma|_J$ admits a Killing axis of squared norm
$\varepsilon$ whose associated function satisfies
$\lambda'\neq0$ throughout $J$ if and only if there
exist smooth functions $x,z,\lambda$ on $J$,
with $z\neq0$ and $\lambda'\neq0$, satisfying
\eqref{eq:reduced-norm}, the third equation of
\eqref{eq:reduced-system}, and the following relations.
First,
\begin{equation}\label{general curvatura y torsi n}
\kappa=-\frac{\varepsilon_1\varepsilon_3\lambda^2}{z}
\frac{dx}{d\lambda},
\qquad
\tau=\lambda+\frac{\lambda^2}{z}\frac{dz}{d\lambda}.
\end{equation}
Second, there are constants $c_1\neq0$ and $c_2$ such that
\begin{equation}\label{ecuaciones de la hipotesis}
\varepsilon^2|\varepsilon-\varepsilon_1x^2|
(\lambda-c_2)^2=c_1^2x^2.
\end{equation}
In that case, a Killing axis is given by
\[
V=xT-\varepsilon_2QN+zB,
\]
with $Q$ defined in \eqref{eq:frenet-Q}.
\end{theorem}

\begin{proof}
\emph{Necessity.}
Let $V$ be a Killing axis with $\lambda'\neq0$ on
$J$. We first show that $Q$ and $z$ are nowhere zero.
If $Q(s_0)=0$ at some $s_0\in J$, the third equation
of \eqref{eq:reduced-system}, together with
$\lambda'(s_0)\neq0$, gives $z(s_0)=0$. As $a\neq0$,
\eqref{eq:frenet-Q} then yields $x(s_0)=0$,
contrary to \eqref{eq:reduced-norm} and
$\varepsilon\neq0$. Hence $Q\neq0$, and the first
reduced equation implies $x'\neq0$ throughout $J$.

Suppose next that $z(s_0)=0$. The third reduced
equation and $Q(s_0)\neq0$ give $\lambda(s_0)=0$.
Differentiating that equation at $s_0$ yields
$z'(s_0)\lambda'(s_0)=0$, so $z'(s_0)=0$.
Using \eqref{eq:frenet-Q} and the first reduced
equation, we obtain
\[
Q(s_0)=\varepsilon_1\frac{a}{b}x(s_0),
\qquad
Q'(s_0)=-\varepsilon_1\varepsilon_2
\frac{a^2}{b^2}\kappa(s_0)x(s_0).
\]
On the other hand, \eqref{eq:reduced-auxiliary}
gives $Q'(s_0)=\kappa(s_0)x(s_0)$.
Because $Q(s_0)\kappa(s_0)\neq0$, we obtain
\[
\varepsilon_1+\varepsilon_2\frac{a^2}{b^2}=0.
\]
Substituting $z(s_0)=0$ and the expression for
$Q(s_0)$ into \eqref{eq:reduced-norm} then gives
$\varepsilon=0$, a contradiction. Thus $z\neq0$;
the third reduced equation also gives $\lambda\neq0$.

Since $\lambda'\neq0$, we can use $\lambda$ as a
parameter. Combining the first and third equations
of \eqref{eq:reduced-system} gives
\[
x'\lambda^2
=-\varepsilon_1\varepsilon_3\kappa z\lambda',
\]
while the second and third give
\[
z'\lambda^2=z(\tau-\lambda)\lambda'.
\]
Dividing by $z\lambda'$ yields
\eqref{general curvatura y torsi n}.

To derive the remaining relation, use the last reduced
equation and \eqref{eq:reduced-norm} to obtain
\[
z\lambda^2+Q\lambda'
 =\frac{\lambda'}{Q}
\bigl(Q^2+\varepsilon_2\varepsilon_3z^2\bigr) =\varepsilon_2\frac{\lambda'}{Q}
(\varepsilon-\varepsilon_1x^2).
\]
Since $x'=-\varepsilon_1\varepsilon_2\kappa Q$,
\[
\frac{z\lambda^2+Q\lambda'}{\kappa}
=-\varepsilon_1\frac{\lambda'}{x'}
(\varepsilon-\varepsilon_1x^2).
\]
Substitution into
\eqref{eq:frenet-third-killing-condition} yields
\begin{equation}\label{eq:first-integral-differential}
\left[\frac{\lambda'}{x'}
(\varepsilon-\varepsilon_1x^2)\right]'
-\varepsilon_1x\lambda'=0.
\end{equation}
Because $x'\neq0$, we may regard $\lambda$ as a
function of $x$, obtaining
\[
(\varepsilon-\varepsilon_1x^2)
\frac{d^2\lambda}{dx^2}
-3\varepsilon_1x\frac{d\lambda}{dx}=0.
\]
The factor $F=\varepsilon-\varepsilon_1x^2$ cannot
vanish on $J$. Otherwise, at a zero of $F$,
the preceding equation would imply
$x\,d\lambda/dx=0$, whereas
$x\neq0$ (because $\varepsilon\neq0$) and
$d\lambda/dx=\lambda'/x'\neq0$.
Thus $F$ has constant sign and integration gives
\[
\frac{d\lambda}{dx}=\frac{C}{|F|^{3/2}},
\qquad C\neq0.
\]
Integrating once more, and absorbing the fixed sign
of $F$ into the constant, we find
\[
\lambda=c_2+
\frac{c_1x}{\varepsilon\sqrt{|F|}},
\qquad c_1\neq0.
\]
Squaring gives \eqref{ecuaciones de la hipotesis}.

\smallskip
\noindent\emph{Sufficiency.}
Conversely, suppose that the hypotheses in the
statement hold. Since $z\lambda'\neq0$, the third
reduced equation implies $Q\lambda\neq0$.
Combining that equation with
\eqref{general curvatura y torsi n}, we recover
\[
x'=-\varepsilon_1\varepsilon_2\kappa Q,
\qquad
z'=\varepsilon_2\varepsilon_3Q(\tau-\lambda).
\]
Hence all three equations of \eqref{eq:reduced-system}
hold. Differentiating \eqref{eq:reduced-norm} gives
\[
0=\varepsilon_1xx'+\varepsilon_2QQ'+\varepsilon_3zz'
=\varepsilon_2Q
\bigl[Q'-\kappa x+(\tau-\lambda)z\bigr].
\]
As $Q\neq0$, this proves \eqref{eq:reduced-auxiliary}.

It remains to establish
\eqref{eq:frenet-third-killing-condition}.
Set $F=\varepsilon-\varepsilon_1x^2$. Equation
\eqref{ecuaciones de la hipotesis} implies that
$F\neq0$: if $F=0$, then $x=0$ because
$c_1\neq0$, contradicting $F=\varepsilon\neq0$.
Also $x'=-\varepsilon_1\varepsilon_2\kappa Q\neq0$.
On any subinterval where $x\neq0$, the first
integral can therefore be written
\[
\lambda-c_2=\pm\frac{c_1x}{\varepsilon\sqrt{|F|}},
\]
with a constant choice of sign. Since $x'$ never
vanishes, $x$ has at most one zero on the connected
interval $J$. Smoothness of $\lambda$ and
$d\lambda/dx\neq0$ force the same sign on both sides
of such a zero, if one occurs. Consequently,
for a nonzero constant $\widetilde c_1$,
\[
\lambda=c_2+
\frac{\widetilde c_1x}{\varepsilon\sqrt{|F|}}
\qquad\text{on }J.
\]
Differentiating gives
\[
F\frac{d^2\lambda}{dx^2}
-3\varepsilon_1x\frac{d\lambda}{dx}=0,
\]
or, equivalently,
\[
\left[\frac{\lambda'}{x'}
(\varepsilon-\varepsilon_1x^2)\right]'
-\varepsilon_1x\lambda'=0.
\]
By the reduced equations and the squared-norm
identity,
\[
\frac{z\lambda^2+Q\lambda'}{\kappa}
=-\varepsilon_1\frac{\lambda'}{x'}
(\varepsilon-\varepsilon_1x^2).
\]
Consequently,
\[
\left(\frac{z\lambda^2+Q\lambda'}{\kappa}\right)'
+x\lambda'   =-\varepsilon_1\left\{
\left[\frac{\lambda'}{x'}
(\varepsilon-\varepsilon_1x^2)\right]'
-\varepsilon_1x\lambda'\right\}=0.
\]
Thus \eqref{eq:frenet-third-killing-condition} holds.
Proposition~\ref{prop:frenet-killing-characterization}
now implies that
$V=xT-\varepsilon_2QN+zB$ is the required Killing
axis along $\gamma|_J$.
\end{proof}

The reduced system also yields a differential constraint
on the modified Lancret-type ratio
$r=(\tau-\lambda)/\kappa$. Unlike the classical ratio
$\tau/\kappa$, this function depends on the chosen
Killing axis. When $W=aT+bN+cB$ is non-null, we
obtain a factorized first-order equation for $r$.

\begin{proposition}\label{prop:differential-consequence}
Under the hypotheses of
Proposition~\ref{prop:frenet-killing-characterization},
let $V$ be a Killing axis with
$\langle V,V\rangle=\varepsilon\neq0$, and set
\[
W=aT+bN+cB,
\qquad r=\frac{\tau-\lambda}{\kappa},
\qquad
D=\langle W,W\rangle
=\varepsilon_1a^2+\varepsilon_2b^2+\varepsilon_3c^2.
\]
If $D\neq0$, then $r$ satisfies
\begin{equation}\label{eq:factorized-consequence}
r'=-\frac{\varepsilon_2\kappa}{bD}
(\varepsilon_1ar+\varepsilon_3c)
\left[(a-cr)^2+
\varepsilon_2b^2(\varepsilon_1+\varepsilon_3r^2)\right].
\end{equation}
\end{proposition}

\begin{proof}
Differentiating \eqref{eq:frenet-Q} and using the
first two equations of \eqref{eq:reduced-system},
we obtain
\[
Q'=\varepsilon_1\frac{a}{b}x'
+\varepsilon_3\frac{c}{b}z'
=\frac{\varepsilon_2\kappa Q}{b}(cr-a).
\]
The auxiliary identity \eqref{eq:reduced-auxiliary}
also gives $Q'=\kappa(x-rz)$. Therefore,
\[
x+\varepsilon_2\frac{a}{b}Q
=r\left(z+\varepsilon_2\frac{c}{b}Q\right).
\]
To avoid confusing these scalar quantities with the
Frenet frame vectors, write
\[
\mathcal A=x+\varepsilon_2\frac{a}{b}Q,
\qquad
\mathcal B=z+\varepsilon_2\frac{c}{b}Q.
\]
Thus $\mathcal A=r\mathcal B$. The definition of
$Q$ implies
\[
\varepsilon_1a\mathcal A
+\varepsilon_3c\mathcal B
=\frac{\varepsilon_2D}{b}Q.
\]
Consequently,
\[
(\varepsilon_1ar+\varepsilon_3c)\mathcal B
=\frac{\varepsilon_2D}{b}Q.
\]
We claim that $\mathcal B$ is nowhere zero.
Otherwise, at a point where $\mathcal B=0$, we also
have $\mathcal A=0$ and hence $Q=0$, since $D\neq0$.
It follows that $z=0$ and then $x=0$, contradicting
\eqref{eq:reduced-norm} and $\varepsilon\neq0$.
Therefore
\begin{equation}\label{eq:ratio-Q}
r=\frac{x+\varepsilon_2\frac{a}{b}Q}
{z+\varepsilon_2\frac{c}{b}Q}.
\end{equation}
Differentiation yields
\[
r'=\frac{x'-rz'
+\varepsilon_2\frac{a-cr}{b}Q'}{\mathcal B}.
\]
Substituting the reduced equations and the expression
for $Q'$ gives
\[
r'=-\frac{\kappa Q}{b^2\mathcal B}
\left[(a-cr)^2+
\varepsilon_2b^2(\varepsilon_1+\varepsilon_3r^2)\right].
\]
Finally,
\[
\frac{Q}{\mathcal B}
=\frac{\varepsilon_2b}{D}
(\varepsilon_1ar+\varepsilon_3c).
\]
Substitution proves \eqref{eq:factorized-consequence}.
\end{proof}

\subsection{Pseudo-null curves}
We now consider $F$-constant Killing helices among pseudo-null
curves, namely, spacelike curves with nonzero null acceleration.
We use the pseudo-orthonormal Frenet frame $\{T,N,B\}$ introduced
in Section~2. Throughout this subsection, the coefficient $a$ is
assumed to be nonzero; further restrictions on $b$ and $c$ will
be specified when needed.

\begin{lemma}\label{lem:pseudonull-reduced-system}
Let $\gamma$ be a pseudo-null $F$-constant Killing helix of
type $(a,b,c)$ in $\R_1^3$, with $a\neq0$, and let $V$ be a
Killing axis satisfying $\langle V,V\rangle=\varepsilon\neq0$.
Write
\[
V=xT+yN+zB,
\]
and define $\overline{\lambda}=-\omega(T,N,B)\lambda,$
where $\omega$ is the ambient volume form and $\lambda$ is the
function in \eqref{propiedadKilling}. Then
\begin{equation}\label{derivadas de xyz}
\begin{aligned}
x'&=-z,\\
y'&=-x-(\tau-\overline{\lambda})y,\\
z'&=(\tau-\overline{\lambda})z.
\end{aligned}
\end{equation}
Moreover,
\begin{equation}\label{Derivada de V for pseudo-null curve}
V'=\overline{\lambda}(yN-zB).
\end{equation}
\end{lemma}

\begin{proof}
The axis condition reads $ax-bz-cy=0$.
Since $a\neq0$ and $\langle V,V\rangle\neq0$, the fields $T$
and $V$ are pointwise linearly independent. Thus
\eqref{propiedadKilling} applies. The Lorentzian cross-product
relations, together with the definition of $\overline{\lambda}$,
give
\[
V'=\overline{\lambda}(yN-zB).
\]
On the other hand, differentiating the Frenet decomposition of
$V$ yields
\[
V'=(x'+z)T+(x+y'+\tau y)N+(z'-\tau z)B.
\]
Comparing components proves \eqref{derivadas de xyz} and
\eqref{Derivada de V for pseudo-null curve}.
\end{proof}

\begin{proposition}[Differential characterization of pseudo-null
$F$-constant Killing helices]
\label{prop:pseudonull-killing-characterization}
Let $\gamma$ be a pseudo-null curve in $\R_1^3$, let
$a,b,c\in\R$ with $a\neq0$, and fix $\varepsilon\neq0$.
Then $\gamma$ admits a Killing axis $V=xT+yN+zB$ of
squared norm $\varepsilon$ and type $(a,b,c)$ if and only if
there exist smooth functions $x,y,z,\overline{\lambda}$ satisfying
\eqref{derivadas de xyz},
\[
ax-bz-cy=0,\qquad x^2-2yz=\varepsilon,
\]
and
\[
\begin{aligned}
z(\overline{\lambda}'-\overline{\lambda}^2)&=0,\\
\left[(\overline{\lambda}'+\overline{\lambda}^2)y
-\overline{\lambda}x\right]'&=\overline{\lambda}z.
\end{aligned}
\]
\end{proposition}

\begin{proof}
Suppose first that $V$ is a Killing axis. By
Lemma~\ref{lem:pseudonull-reduced-system}, its components
satisfy \eqref{derivadas de xyz} and
\eqref{Derivada de V for pseudo-null curve}.
Differentiating the latter and using the pseudo-null Frenet
equations gives
\[
V''= -\overline{\lambda}zT
+\left[(\overline{\lambda}'+\overline{\lambda}^2)y
-\overline{\lambda}x\right]N +(\overline{\lambda}^2-\overline{\lambda}')zB.
\]
Thus the condition $\langle V'',N\rangle=0$ is equivalent to
$z(\overline{\lambda}'-\overline{\lambda}^2)=0$.
Set
\[
K=(\overline{\lambda}'+\overline{\lambda}^2)y
-\overline{\lambda}x.
\]
A further differentiation gives
\[
\langle V'''-\tau V'',B\rangle
=-(K'-\overline{\lambda}z).
\]
The third Killing condition in
Proposition~\ref{equivalenciaKilling pseudo-null curve}
therefore yields $K'=\overline{\lambda}z$.
The algebraic conditions follow from the axis condition and
$\langle V,V\rangle=\varepsilon$.

Conversely, assume the stated relations and define
$V=xT+yN+zB$. The reduced system implies
\eqref{Derivada de V for pseudo-null curve}; hence
$\langle V',T\rangle=0$. The two additional differential
conditions give
\[
\langle V'',N\rangle=0,
\qquad \langle V'''-\tau V'',B\rangle=0.
\]
Proposition~\ref{equivalenciaKilling pseudo-null curve}
shows that $V$ is the restriction of an ambient Killing
field. The algebraic conditions ensure the prescribed
orthogonality and nonzero constant squared norm, completing
the proof.
\end{proof}

\subsubsection{The case $abc\neq0$}
We first assume that all three coefficients are nonzero.
By the third equation of \eqref{derivadas de xyz}, on a
connected interval either $z\equiv0$ or $z$ is nowhere zero.
We treat these cases separately.

\begin{theorem}[The case $z\equiv0$]
\label{thm:pseudonull-z-zero}
Let $\gamma$ be a pseudo-null curve in $\R_1^3$, and let
$abc\neq0$. Then $\gamma$ admits an $F$-constant Killing
axis of type $(a,b,c)$ with squared norm
$\varepsilon\neq0$ and $z\equiv0$ if and only if
$\varepsilon>0$ and
\[
\tau''+\left(2\tau+\frac ca\right)\tau'=0.
\]
In this case, one such axis is
\[
V=x_0\left(T+\frac acN\right),
\qquad x_0^2=\varepsilon.
\]
\end{theorem}

\begin{proof}
\emph{Necessity.}
Suppose that $V=xT+yN$ is a Killing axis with $z\equiv0$.
The reduced system gives $x=x_0$ constant, and the axis
condition yields $y=(a/c)x_0$. Consequently,
$\varepsilon=x_0^2>0$. Since $y'=0$, the second reduced
equation gives
\[
\overline{\lambda}=\tau+\frac ca.
\]
The second differential condition of
Proposition~\ref{prop:pseudonull-killing-characterization}
then reduces to
\[
\left[\frac ac
(\overline{\lambda}'+\overline{\lambda}^2)
-\overline{\lambda}\right]'=0.
\]
Substituting $\overline{\lambda}=\tau+c/a$ yields
$\tau''+(2\tau+c/a)\tau'=0$.

\smallskip
\noindent\emph{Sufficiency.}
Conversely, assume the displayed differential equation and
$\varepsilon>0$. Choose $x_0^2=\varepsilon$ and set
\[
x=x_0,\qquad y=\frac acx_0,\qquad z=0,
\qquad \overline{\lambda}=\tau+\frac ca.
\]
These functions satisfy the reduced system, the axis
condition, and the squared-norm relation. The first
additional condition of
Proposition~\ref{prop:pseudonull-killing-characterization}
is automatic because $z=0$; the second is precisely the
assumed equation for $\tau$. The proposition therefore
provides the stated Killing axis.
\end{proof}

The next lemma establishes a rigidity property: when
$abc\neq0$, a Killing axis with $z\neq0$ must be parallel.

\begin{lemma}\label{lem:pseudonull-nonzero-z-parallel}
Let $\gamma$ be a pseudo-null $F$-constant Killing helix
of type $(a,b,c)$ with $abc\neq0$. Suppose that it admits
a Killing axis $V=xT+yN+zB$ with
$\langle V,V\rangle=\varepsilon\neq0$. If $z$ is nowhere
zero on a connected interval $J$, then
$\overline{\lambda}\equiv0$ on $J$; consequently,
$V$ is parallel on $J$.
\end{lemma}

\begin{proof}
Since $z\neq0$, the second Killing condition gives
$\overline{\lambda}'=\overline{\lambda}^2$.
By uniqueness for this scalar differential equation,
either $\overline{\lambda}\equiv0$ or
$\overline{\lambda}$ is nowhere zero on $J$.
Suppose the latter. Substituting
$\overline{\lambda}'=\overline{\lambda}^2$
into the third Killing condition gives
\[
(6\overline{\lambda}-2\tau)y-3x=0.
\]
Set $r=\tau-\overline{\lambda}$. Differentiating
$ax-bz-cy=0$ and using \eqref{derivadas de xyz}, we obtain
\[
(c+ar)x=(a+2br)z,
\]
whereas the preceding Killing condition becomes
\[
(4\overline{\lambda}-2r)y=3x.
\]
We distinguish the cases $\Delta=2bc-a^2\neq0$ and
$\Delta=0$.

\smallskip
\noindent\emph{Case $\Delta\neq0$.}
The relation $(c+ar)x=(a+2br)z$ implies
$c+ar\neq0$ on $J$. Otherwise, since $z\neq0$,
both $c+ar$ and $a+2br$ would vanish, forcing
$\Delta=0$. Therefore
\[
\frac{x}{z}=\frac{a+2br}{c+ar}.
\]
Differentiation, using $x'=-z$ and $z'=rz$, gives
\[
r'=-\frac{(c+ar)(2br^2+2ar+c)}{\Delta}.
\]
The axis condition also yields
\[
\frac{y}{z}=
\frac{a^2-bc+abr}{c(c+ar)}.
\]
Hence
\[
(4\overline{\lambda}-2r)(a^2-bc+abr)
=3c(a+2br).
\]
The factor $a^2-bc+abr$ is nowhere zero: if it
vanished, the last equation would give $a+2br=0$,
and the preceding relation would force $\Delta=0$.
Thus $\overline{\lambda}=R(r)$, where
\[
R(r)=\frac r2+
\frac{3c(a+2br)}{4(a^2-bc+abr)}.
\]
The equation $\overline{\lambda}'=\overline{\lambda}^2$
now becomes
\[
R'(r)\left[-\frac{(c+ar)(2br^2+2ar+c)}{\Delta}\right]
=R(r)^2.
\]
The function $r$ cannot be constant, since that would
make $\overline{\lambda}$ constant, contradicting
$\overline{\lambda}'=\overline{\lambda}^2\neq0$.
Its image therefore contains an interval, so the last
equality would be an identity of rational functions.
This is impossible: as $|r|\to\infty$,
\[
R(r)=\frac r2+O(1),\qquad
R'(r)=\frac12+O(r^{-2}),
\]
whereas the factor multiplying $R'(r)$ has leading
term $-2ab r^3/\Delta$. The left-hand side has
cubic growth, while the right-hand side has quadratic
growth. This contradiction rules out $\Delta\neq0$.

\smallskip
\noindent\emph{Case $\Delta=0$.}
Here $a^2=2bc$, so the axis and squared-norm
conditions imply
\[
\varepsilon=\left(x-\frac acz\right)^2.
\]
By continuity on the connected interval, the function
$d=x-(a/c)z$ is a nonzero constant. Substituting
$x=d+(a/c)z$ into $(c+ar)x=(a+2br)z$ gives
$(c+ar)d=0$, hence $r=-c/a$. In particular,
$z'=-(c/a)z$. Set
\[
t=\frac ac\frac zd.
\]
Then $t\neq0$ and $t'=-(c/a)t\neq0$. Using
$a^2=2bc$, we obtain
\[
x=d(1+t),\qquad
 y=\frac acd\left(1+\frac t2\right).
\]
The relation $(4\overline{\lambda}-2r)y=3x$ yields
\[
\overline{\lambda}
=\frac ca\frac{1+2t}{4+2t}.
\]
The denominator cannot vanish on $J$, since the
original algebraic relation would then be inconsistent.
Differentiating and imposing
$\overline{\lambda}'=\overline{\lambda}^2$ gives
\[
4t^2+10t+1=0.
\]
This polynomial identity forces the continuous function
$t$ to be constant, contrary to $t'\neq0$. Both cases lead to contradictions. Therefore $\overline{\lambda}\equiv0$. By
\eqref{Derivada de V for pseudo-null curve}, $V'=0$.
\end{proof}
For the case $z\neq0$, define, wherever $c+a\tau\neq0$,
\begin{equation}\label{eq:pseudonull-Phi}
\Phi(s)=\frac{a+2b\tau(s)}{c+a\tau(s)}.
\end{equation}

\begin{theorem}[The case $z\neq0$]
\label{thm:pseudonull-general}
Let $\gamma$ be a pseudo-null curve in $\R_1^3$, let
$abc\neq0$, fix $\varepsilon\neq0$, and let $J$ be a
connected open subinterval of its parameter domain.
Then $\gamma|_J$ admits a Killing axis of type $(a,b,c)$
with squared norm $\varepsilon$ and $z\neq0$ throughout
$J$ if and only if one of the following conditions holds.

\smallskip
\noindent\emph{(i) Regular case.}
The function $c+a\tau$ is nowhere zero on $J$,
$\Phi$ satisfies
\begin{equation}\label{ecuaciondiferencialpseudonull}
\Phi'+\tau\Phi+1=0,
\end{equation}
and, for some $s_0\in J$,
$F(s_0)=\Phi(s_0)^2-\frac{2a}{c}\Phi(s_0)
+\frac{2b}{c}$
has the same sign as $\varepsilon$. This sign condition
then holds at every point of $J$. A Killing axis is
\begin{equation}\label{ejedos}
V=u_0e^{\int_{s_0}^{s}\tau(t)\,dt}
\left[\Phi T+\left(\frac ac\Phi-\frac bc\right)N+B\right],
\end{equation}
where $u_0\neq0$ satisfies $u_0^2F(s_0)=\varepsilon$.

\smallskip
\noindent\emph{(ii) Singular case.}
We have $a^2=2bc,$ $\tau=-\frac ca,$ $\varepsilon>0$
throughout $J$. Fix $s_0\in J$, choose $d$ with
$d^2=\varepsilon$, and let $u_0\neq0$. Define
\[
\begin{aligned}
z(s)&=u_0e^{-\frac ca(s-s_0)},\\
x(s)&=d+\frac acz(s),\\
y(s)&=\frac acd+\frac bcz(s).
\end{aligned}
\]
Then $V=xT+yN+zB$ is a Killing axis. In both cases, every Killing axis subject to the stated hypotheses is parallel.
\end{theorem}
\begin{proof}
\emph{Necessity.}
Let $V=xT+yN+zB$ be a Killing axis with $z\neq0$
throughout $J$. By
Lemma~\ref{lem:pseudonull-nonzero-z-parallel},
$\overline{\lambda}=0$, so
\begin{equation}\label{primeraecucion}
\begin{aligned}
x'&=-z,\\
y'&=-x-\tau y,\\
z'&=\tau z.
\end{aligned}
\end{equation}
In particular,
\begin{equation}\label{soluciondela ecaucion}
z=u_0e^{\int_{s_0}^{s}\tau(t)\,dt},
\qquad u_0\neq0.
\end{equation}
The axis condition gives $y=(ax-bz)/c$. Differentiating
and using \eqref{primeraecucion} yields
\begin{equation}\label{dos}
(c+a\tau)x=(a+2b\tau)z.
\end{equation}

Suppose first that $c+a\tau$ is nowhere zero on $J$.
Then $x=\Phi z$, and differentiation gives
$(\Phi'+\tau\Phi+1)z=0$. Since $z\neq0$,
\eqref{ecuaciondiferencialpseudonull} follows. Also,
$y=(a\Phi-b)z/c$, and therefore
\[
\varepsilon=z^2F,
\qquad F=\Phi^2-\frac{2a}{c}\Phi+\frac{2b}{c}.
\]
In particular, $F(s_0)$ and $\varepsilon$ have the same
sign, and substitution yields \eqref{ejedos}.

Suppose instead that $c+a\tau$ vanishes somewhere in
$J$. Since $z\neq0$, equation \eqref{dos} implies that
$a+2b\tau$ also vanishes at that point, whence
$a^2=2bc$. The axis and norm conditions then give
\[
\varepsilon=\left(x-\frac acz\right)^2.
\]
Thus $\varepsilon>0$ and $d=x-(a/c)z$ is a nonzero
constant. Under $a^2=2bc$, equation \eqref{dos}
reduces to $(c+a\tau)d=0$, so $\tau=-c/a$ on all
of $J$. The formulas in (ii) now follow from
\eqref{primeraecucion} and the axis condition.

\smallskip
\noindent\emph{Sufficiency.}
In case (i), choose $u_0\neq0$ with
$u_0^2F(s_0)=\varepsilon$, and define
\[
z=u_0e^{\int_{s_0}^{s}\tau(t)\,dt},
\qquad x=\Phi z,\qquad y=\frac{ax-bz}{c}.
\]
The equation for $\Phi$ gives $x'=-z$, while
$z'=\tau z$ holds by construction. Since
$(c+a\tau)\Phi=a+2b\tau$, differentiation of the
formula for $y$ gives $y'=-x-\tau y$.
Consequently, \eqref{primeraecucion} holds and $V'=0$.
The axis condition is automatic, and the squared norm,
being constant, equals its value
$u_0^2F(s_0)=\varepsilon$ at $s_0$.
Furthermore, differentiating $F$ using
\eqref{ecuaciondiferencialpseudonull} and the identity
$(c+a\tau)\Phi=a+2b\tau$ gives $F'=-2\tau F$;
hence its sign is constant on $J$.

In case (ii), define $x,y,z$ as stated. Direct
substitution, using $a^2=2bc$ and $\tau=-c/a$, gives
\[
x'=-z,\qquad y'=-x-\tau y,\qquad z'=\tau z,
\]
and
\[
ax-bz-cy=0,\qquad x^2-2yz=d^2=\varepsilon.
\]
Thus $V'=0$ and $V$ is again the restriction of
a constant ambient Killing vector field. This proves
both sufficiency statements and the asserted parallelism.
\end{proof}

\subsubsection{The case $c=0$}
We now consider $F$-constant Killing helices of type
$(a,b,0)$ with $a,b\neq0$. Here the squared-norm
condition forces $z\neq0$, and the characterization
reduces to a constant pseudo-torsion condition.

\begin{theorem}\label{thm:pseudonull-c-zero}
Let $\gamma$ be a pseudo-null curve with frame
$\{T=\gamma',N,B\}$, let $a,b\neq0$, and fix
$\varepsilon\neq0$. Then $\gamma$ admits a Killing
axis of type $(a,b,0)$ with squared norm $\varepsilon$
if and only if
\begin{equation}\label{intrinsecados}
\tau(s)=-\frac ab
\qquad\text{for all }s.
\end{equation}
In this case, a Killing axis is
\begin{equation}\label{eq:pseudonull-axis-c-zero}
V=u_0e^{-\frac ab s}
\left[T+
\left(\frac{b}{2a}
-\frac{\varepsilon b}{2au_0^2}e^{2\frac ab s}\right)N
+\frac abB\right],
\end{equation}
where $u_0\neq0$ is arbitrary. Every such axis is parallel.
\end{theorem}

\begin{proof}
\emph{Necessity.}
Let $V=xT+yN+zB$ be a Killing axis of type
$(a,b,0)$ with $\langle V,V\rangle=\varepsilon\neq0$.
Set $k=a/b\neq0$. The axis condition gives $z=kx$.
If $x$ vanished at any point, then $z$ would also
vanish there, giving $\varepsilon=x^2-2yz=0$.
Thus $x$ and $z$ are nowhere zero. From the first
and third reduced equations, we obtain
\[
x'=-kx,\qquad \overline{\lambda}=\tau+k.
\]
Since $z\neq0$, the second Killing condition gives
$\overline{\lambda}'=\overline{\lambda}^2$.
Suppose that $\overline{\lambda}$ is not identically
zero. By uniqueness, it is nowhere zero. The third
Killing condition then reduces to
\[
(4\overline{\lambda}+2k)y=3x.
\]
Using $y=(x^2-\varepsilon)/(2kx)$, we obtain
\[
2(\overline{\lambda}-k)x^2
=(2\overline{\lambda}+k)\varepsilon.
\]
Set $w=x^2$. Since $x'=-kx$, we have
$w'=-2kw\neq0$. The preceding identity gives
\[
\overline{\lambda}
=\frac{k(2w+\varepsilon)}{2(w-\varepsilon)}.
\]
The denominator cannot vanish: if $w=\varepsilon$,
the preceding algebraic relation would imply
$3k\varepsilon=0$, contrary to $k\varepsilon\neq0$.
Differentiating and using
$\overline{\lambda}'=\overline{\lambda}^2$ yields
\[
(2w+\varepsilon)^2=12\varepsilon w,
\qquad\text{or equivalently}\qquad
4w^2-8\varepsilon w+\varepsilon^2=0.
\]
As $\varepsilon$ is fixed, this forces the continuous
function $w$ to be constant on a connected interval,
contradicting $w'\neq0$. Hence
$\overline{\lambda}\equiv0$, and
$\tau=-k=-a/b$. In particular, every such axis
is parallel.

\smallskip
\noindent\emph{Sufficiency.}
Conversely, assume $\tau=-a/b$, and let $k=a/b$.
Choose any $u_0\neq0$ and set
\[
u=u_0e^{-ks},\qquad
x=u,\qquad z=ku,\qquad
y=\frac{u^2-\varepsilon}{2ku}.
\]
Then $ax-bz=0$ and $x^2-2yz=\varepsilon$.
A direct computation gives
\[
x'=-z,\qquad y'=-x-\tau y,
\qquad z'=\tau z.
\]
By the pseudo-null Frenet equations, $V'=0$ for
$V=xT+yN+zB$. Thus $V$ is the restriction of a
constant ambient Killing field, and its Frenet
expansion is exactly \eqref{eq:pseudonull-axis-c-zero}.
\end{proof}

\subsection{Null curves}
We now study $F$-constant Killing helices among null curves
parameterized by pseudo-arc length. After deriving a reduced system
and a rigidity property for Killing axes, we treat nonconstant torsion,
a special class of axes for constant torsion, and the case $c=0$.

\begin{lemma}\label{lem:null-reduced-system}
Let $\gamma$ be a null $F$-constant Killing helix of type
$(a,b,c)$ in $\R_1^3$, with Frenet frame $\{T,N,B\}$ and
torsion $\tau$. Let $V$ be a Killing axis with
$\langle V,V\rangle=\varepsilon\neq0$, and write
\[
V=xT+yN+zB.
\]
Set $\overline{\lambda}=-\omega(T,N,B)\lambda$, where
$\omega$ is the ambient volume form and $\lambda$ is the
function in \eqref{propiedadKilling}. Then
\begin{equation}\label{derivadas de xyz caso nulo}
\begin{aligned}
x'&=-(\tau-\overline{\lambda})y,\\
y'&=-x-(\tau-\overline{\lambda})z,\\
z'&=-y.
\end{aligned}
\end{equation}
Moreover,
\begin{equation}\label{Derivada de V for null curve}
V'=\overline{\lambda}(yT+zN).
\end{equation}
\end{lemma}

\begin{proof}
Since $T$ is null and $\langle V,V\rangle\neq0$,
$T$ and $V$ are pointwise linearly independent. Thus
\eqref{propiedadKilling} applies. The null frame relations give
\[
\langle T,V\rangle=-z,\qquad
\langle N,V\rangle=y,\qquad
\langle B,V\rangle=-x.
\]
Using the Lorentzian cross product and the definition of
$\overline{\lambda}$, we obtain
$V'=\overline{\lambda}(yT+zN)$. On the other hand,
the null Frenet equations give
\[
V'=(x'+\tau y)T+(x+y'+\tau z)N+(y+z')B.
\]
Comparison of the Frenet components proves both identities.
\end{proof}

The following observation will be used to identify cases in which
Killing axes must be parallel.

\begin{lemma}[A rigidity property]\label{lem:null-rigidity-observation}
Under the hypotheses of Lemma~\ref{lem:null-reduced-system},
let $J$ be a connected open interval on which $z$ does not
vanish identically on any nonempty open subinterval. Then
$\overline{\lambda}$ is constant on $J$ and
\[
\overline{\lambda}^{\,2}y=0.
\]
In particular, if $y$ is not identically zero on $J$, then
$\overline{\lambda}=0$ and $V$ is parallel on $J$.
\end{lemma}

\begin{proof}
Differentiating \eqref{Derivada de V for null curve} and
using \eqref{derivadas de xyz caso nulo}, we find
\[
V''=(\overline{\lambda}'y-\overline{\lambda}x
+\overline{\lambda}^2z)T
+\overline{\lambda}'zN+\overline{\lambda}zB.
\]
The second Killing condition in
Proposition~\ref{equivalenciaKilling null curve} gives
$\overline{\lambda}'z=0$. By hypothesis, the set where
$z\neq0$ is dense in $J$, and continuity implies
$\overline{\lambda}'=0$ on $J$. Write
$\overline{\lambda}=\overline{\lambda}_0$.
Then
\[
V''=\overline{\lambda}_0
(-x+\overline{\lambda}_0z)T
+\overline{\lambda}_0zB.
\]
Differentiating once more and applying the third Killing
condition yields
\[
0=\langle V'''-\tau V',B\rangle
=2\overline{\lambda}_0^2y.
\]
If $y$ is not identically zero, this forces
$\overline{\lambda}_0=0$. Hence $V'=0$ by
\eqref{Derivada de V for null curve}.
\end{proof}

\subsubsection{Nonconstant torsion}
We first assume $b,c\neq0$ and consider intervals where
$\tau$ is nonconstant and $c\tau-a\neq0$. Define
\begin{equation}\label{eq:null-rho-psi}
\rho=\frac{a+c\tau}{b},\qquad
\Psi=\frac{b^2-c(a+c\tau)}{c\tau-a}.
\end{equation}

\begin{theorem}\label{thm:null-nonconstant-torsion}
Let $\gamma$ be a null curve in $\R_1^3$ parameterized
by pseudo-arc length, and let $a,b,c\in\R$ with
$b,c\neq0$. Fix $\varepsilon\neq0$ and a connected
open interval $J$ on which $\tau$ is nonconstant and
$c\tau-a\neq0$. Define $\rho,\Psi$ by
\eqref{eq:null-rho-psi}, and set
\[
G=1+\frac{2\Psi(b^2+a\Psi)}{b^2c}.
\]
Then $\gamma|_J$ admits a Killing axis of type $(a,b,c)$
with squared norm $\varepsilon$ if and only if
\begin{equation}\label{ecuaciondiferencialnull}
\Psi'-\rho\Psi-b=0
\end{equation}
and $G(s_0)$ has the same sign as $\varepsilon$ for some
$s_0\in J$. In this case, a Killing axis is
\begin{equation}\label{eq:null-axis-nonconstant}
V=u_0e^{-\int_{s_0}^{s}\rho(t)\,dt}
\left[\frac{b^2+a\Psi}{bc}T+N-\frac{\Psi}{b}B\right],
\end{equation}
where $u_0\neq0$ satisfies $u_0^2G(s_0)=\varepsilon$.
Every Killing axis satisfying these hypotheses is parallel.
\end{theorem}

\begin{proof}
\emph{Necessity.}
Let $V=xT+yN+zB$ be a Killing axis as in the statement.
We first show that $z$ cannot vanish identically on any open
subinterval of $J$. Indeed, $z\equiv0$ would imply
$y=-z'\equiv0$; the axis condition
$-az+by-cx=0$ would then give $x\equiv0$, contradicting
$\langle V,V\rangle=\varepsilon\neq0$.
Lemma~\ref{lem:null-rigidity-observation} therefore implies
that $\overline{\lambda}$ is constant and
$\overline{\lambda}^{\,2}y=0$.

If $\overline{\lambda}\neq0$, then $y\equiv0$, so
$z'=0$. The axis condition yields $x=-(a/c)z$.
Because $\varepsilon=y^2-2xz\neq0$, we have $z\neq0$.
The second equation of \eqref{derivadas de xyz caso nulo}
now gives $\tau=\overline{\lambda}+a/c$, contrary to
the nonconstancy of $\tau$. Hence
$\overline{\lambda}=0$ and $V'=0$.
The reduced system becomes
\begin{align}
x'+\tau y&=0,\label{Primera}\\
x+y'+\tau z&=0,\notag\\
y+z'&=0.\label{tercera}
\end{align}

The axis condition can be written as
\begin{equation}\label{condition V for null curve}
-az+by-cx=0,\qquad x=\frac{by-az}{c}.
\end{equation}
Differentiating this expression and using
\eqref{Primera} and \eqref{tercera} gives
\begin{equation}\label{derivada de la y}
y'=-\frac{a+c\tau}{b}\,y=-\rho y.
\end{equation}
The function $y$ is nowhere zero on $J$. Indeed, if
$y$ vanished at some point, uniqueness for
\eqref{derivada de la y} would imply $y\equiv0$.
Then $z$ would be constant, $x=-(a/c)z$, and
$\varepsilon\neq0$ would imply $z\neq0$. The second
equation above would force $\tau=a/c$, a contradiction.
Thus
\[
y=u_0e^{-\int_{s_0}^{s}\rho(t)\,dt},\qquad u_0\neq0.
\]
Substituting \eqref{condition V for null curve} and
\eqref{derivada de la y} into $x+y'+\tau z=0$
yields
\begin{equation}\label{ecuacion de z}
z=-\frac{\Psi}{b}\,y.
\end{equation}
Differentiating and using $z'=-y$ and $y'=-\rho y$ gives
\[
-\frac{\Psi'-\rho\Psi}{b}y=-y.
\]
Since $y\neq0$, this is exactly
\eqref{ecuaciondiferencialnull}. The axis condition then
gives $x=(b^2+a\Psi)y/(bc)$, proving
\eqref{eq:null-axis-nonconstant}. Finally,
\[
\varepsilon=y^2-2xz
=y^2\left[1+\frac{2\Psi(b^2+a\Psi)}{b^2c}\right]
=y^2G.
\]
Evaluation at $s_0$ yields $\varepsilon=u_0^2G(s_0)$,
so $G(s_0)$ and $\varepsilon$ have the same sign.

\smallskip
\noindent\emph{Sufficiency.}
Conversely, assume \eqref{ecuaciondiferencialnull} and the
stated sign condition. Choose $u_0\neq0$ with
$u_0^2G(s_0)=\varepsilon$, and define
\[
y=u_0e^{-\int_{s_0}^{s}\rho(t)\,dt},\qquad
z=-\frac{\Psi}{b}y,\qquad
x=\frac{by-az}{c}.
\]
The axis condition holds by construction. Moreover,
\[
y'=-\rho y,\qquad
z'=-\frac{\Psi'-\rho\Psi}{b}y=-y,
\]
while
\[
x'=\frac{by'-az'}{c}
=\frac{-b\rho+a}{c}y=-\tau y.
\]
By the definition of $\Psi$,
\[
x+y'+\tau z
=\frac{b^2-c(a+c\tau)-(c\tau-a)\Psi}{bc}\,y=0.
\]
Thus all three equations in \eqref{Primera}--\eqref{tercera}
hold, and the null Frenet equations give $V'=0$.
Hence $V$ is the restriction of a constant ambient
Killing field and its squared norm is constant. Since
$\langle V(s_0),V(s_0)\rangle=u_0^2G(s_0)=\varepsilon$,
it has the prescribed norm throughout $J$.
\end{proof}

\subsubsection{Constant torsion}
For constant torsion, nonparallel Killing axes may occur.
The following result concerns the subclass of axes whose
normal component vanishes identically; it does not classify
all possible axes for constant-torsion curves.

\begin{corollary}\label{cor:null-constant-torsion}
Let $\gamma$ be a null curve in $\R_1^3$ parameterized
by pseudo-arc length, let $a,c\in\R$ be nonzero constants,
and let $b\in\R$. Fix $\varepsilon\neq0$. Then $\gamma$
admits a Killing axis $V=xT+yN+zB$ of type $(a,b,c)$,
with squared norm $\varepsilon$ and $y\equiv0$, if and only if
$\tau$ is constant and $\varepsilon c/a>0$.
In this case, one such axis is
\begin{equation}\label{eq:null-constant-axis}
V=z_0\left(-\frac acT+B\right),\qquad
z_0=\sqrt{\frac{\varepsilon c}{2a}}.
\end{equation}
Its associated parameter in
\eqref{Derivada de V for null curve} is
$\overline{\lambda}=\tau-a/c$. Consequently, this axis
is parallel precisely when $\tau=a/c$.
\end{corollary}

\begin{proof}
\emph{Necessity.}
Let $V=xT+zB$ be a Killing axis with $y\equiv0$.
The third reduced equation gives $z'=0$; write
$z=z_0$. The axis condition gives $x=-(a/c)z_0$.
The squared-norm condition becomes
\[
\varepsilon=-2xz_0=\frac{2a}{c}z_0^2,
\]
so $z_0\neq0$ and $\varepsilon c/a>0$.
The second reduced equation gives
$\overline{\lambda}=\tau-a/c$.
The second Killing condition, as computed in
Lemma~\ref{lem:null-rigidity-observation}, yields
$z_0\overline{\lambda}'=0$. Thus
$\overline{\lambda}'=0$ and $\tau$ is constant.

\smallskip
\noindent\emph{Sufficiency.}
Suppose that $\tau$ is constant and $\varepsilon c/a>0$.
Choose $z_0$ as in \eqref{eq:null-constant-axis} and set
$V=z_0(-aT/c+B)$. Directly,
\[
\langle aT+bN+cB,V\rangle=0,
\qquad\langle V,V\rangle=\varepsilon.
\]
Writing $\overline{\lambda}_0=\tau-a/c$, the null
Frenet equations give
\[
V'=z_0\overline{\lambda}_0N,\qquad
V''=z_0\overline{\lambda}_0(\tau T+B),\qquad
V'''=2\tau z_0\overline{\lambda}_0N.
\]
These identities imply
\[
\langle V',T\rangle=0,\quad
\langle V'',N\rangle=0,\quad
\langle V'''-\tau V',B\rangle=0.
\]
By Proposition~\ref{equivalenciaKilling null curve}, $V$ is
the restriction of an ambient Killing field, and it is the
required axis.
\end{proof}

\begin{remark}
The corollary only concerns Killing axes with $y\equiv0$.
It does not assert that all Killing axes associated with
constant-torsion $F$-constant Killing helices have this form.
\end{remark}

\subsubsection{The case $c=0$}
Finally, we consider axes of type $(a,b,0)$, where
$a,b\neq0$. In this case the existence condition can be
expressed explicitly in terms of the torsion, and every
admissible Killing axis is parallel.

\begin{theorem}\label{thm:null-c-zero}
Let $\gamma$ be a null curve in $\R_1^3$ parameterized
by pseudo-arc length, with torsion $\tau$. Let $a,b\in\R$
be nonzero constants and fix $\varepsilon\neq0$.
Then $\gamma$ admits a Killing axis of type $(a,b,0)$
with squared norm $\varepsilon$ if and only if there
exists a constant $r\neq0$ such that
\begin{equation}\label{intrisecatres}
\tau(s)=\frac{a^2}{2b^2}
+\frac{\varepsilon}{2r^2}e^{\frac{2a}{b}s}.
\end{equation}
Every such axis is parallel, and one is given by
\begin{equation}\label{ejetres}
\begin{aligned}
V={}&\left(\frac{ra^2}{2b^2}e^{-\frac ab s}
-\frac{\varepsilon}{2r}e^{\frac ab s}\right)T
+\frac{ar}{b}e^{-\frac ab s}N
+re^{-\frac ab s}B.
\end{aligned}
\end{equation}
\end{theorem}

\begin{proof}
\emph{Necessity.}
Let $V=xT+yN+zB$ be a Killing axis of type
$(a,b,0)$ with $\langle V,V\rangle=\varepsilon\neq0$.
Set $k=a/b\neq0$. The axis condition gives $y=kz$.
Since $\varepsilon=y^2-2xz\neq0$, $z$ is nowhere zero,
and hence $y=kz$ is nowhere zero as well.
Lemma~\ref{lem:null-rigidity-observation} implies
$\overline{\lambda}=0$; thus $V'=0$.
The reduced system gives
\[
z'=-y=-kz,
\]
so $z=re^{-ks}$ for a nonzero constant $r$.
The squared-norm relation then gives
\[
x=\frac{y^2-\varepsilon}{2z}
=\frac{k^2}{2}z-\frac{\varepsilon}{2z}.
\]
Differentiating and using $z'=-kz$, we obtain
\[
x'=-\frac{k^3}{2}z-\frac{\varepsilon k}{2z}.
\]
On the other hand, the first reduced equation gives
$x'=-\tau y=-k\tau z$. Comparing these expressions
and using $kz\neq0$ yields
\[
\tau=\frac{k^2}{2}+\frac{\varepsilon}{2z^2},
\]
which is \eqref{intrisecatres}.

\smallskip
\noindent\emph{Sufficiency.}
Conversely, suppose that \eqref{intrisecatres} holds,
and define
\[
k=\frac ab,\qquad z=re^{-ks},\qquad
y=kz,\qquad x=\frac{k^2}{2}z-\frac{\varepsilon}{2z}.
\]
Then $-az+by=0$ and $y^2-2xz=\varepsilon$.
Using the expression for $\tau$, direct differentiation
gives
\[
x'=-\tau y,\qquad
y'=-x-\tau z,\qquad z'=-y.
\]
The null Frenet equations therefore imply $V'=0$ for
$V=xT+yN+zB$. Hence $V$ is the restriction of a
constant ambient Killing vector field. Substitution of
$x,y,z$ into its Frenet decomposition gives
\eqref{ejetres}, completing the proof.
\end{proof}

\medskip
\begin{example}[A null curve outside the preceding families]
We exhibit a null curve satisfying our orthogonality condition
but not the conditions defining the previously studied null
whirl and general slant helices
\cite{Hec-Will2025,PascualOrtegaSlantHelices}.
Let $\gamma$ be a null curve whose torsion solves
\[
\tau'=(1-\tau)(1+\tau^2),\qquad \tau(0)=0.
\]
The null Frenet equations determine such a curve locally,
up to an ambient isometry. Set
\[
V=\frac{T+(1-\tau)N-\tau B}{\sqrt{1+\tau^2}}.
\]
Direct differentiation shows that $V'=0$, while the null
frame identities give
\[
\langle V,V\rangle=1,\qquad
\langle T+N+B,V\rangle=0.
\]
Thus $\gamma$ is an $F$-constant Killing helix of type
$(1,1,1)$. At $s=0$, the torsion satisfies
\[
\tau'=1,\qquad \tau''=-1,\qquad \tau'''=3,
\]
and hence
\[
\left[\tau'\tau'''-(\tau'')^2\right]_{s=0}=2.
\]
This excludes all exponential torsion profiles of null
general whirl curves in \cite{Hec-Will2025}.
To exclude null general slant helices with a non-null ambient
Killing axis, suppose that such an axis had constant normal
component $y=d$. The null Killing conditions imply that
$\tau$ is constant when $d=0$; when $d\neq0$, the axis is
parallel and its binormal component $z$ satisfies
$z'=-d$ and $z\tau'=2d\tau$.
Since $\tau(0)=0$ and $\tau'(0)=1$, we would have $z(0)=0$.
Differentiation at $s=0$ then gives $-d=2d$, a contradiction.
Thus the example lies outside both earlier classes under the
non-null ambient-Killing convention used here.
\end{example}

\section*{Acknowledgements}
The authors thank Universidad del Cauca for providing research
time through project VRI ID 6235. The second author acknowledges
partial support from the Asociaci\'on Universitaria Iberoamericana
de Postgrado (AUIP).

\section*{Statements and Declarations}
\subsection*{Competing interests}
The authors declare that they have no competing interests relevant
to the content of this article.

\end{document}